\documentclass[reqno]{amsart} 

\usepackage{amsmath}
\usepackage{amssymb}
\usepackage{amscd}
\usepackage[all]{xy}
\CompileMatrices
\input{xypic}

\theoremstyle{plain}
\newtheorem{thm}{Theorem}[section]
\newtheorem{prop}[thm]{Proposition}

\newtheorem{cor}[thm]{Corollary}
\newtheorem{cor*}[thm]{Corollary}
\newtheorem*{thm*}{Theorem}
\newtheorem*{prop*}{Proposition}
\theoremstyle{definition}
\newtheorem{defn}[thm]{Definition}

\theoremstyle{remark}

\newtheorem{remark}{Remark}

\newcommand{\F}{\mathbb F}

\newcommand\sub{\subseteq}

\newcommand\dph{\text{depth}\,}
\newcommand\as{\text{Ass}\,}
\newcommand\rk{\text{rk }}
\newcommand\an{\text{ann}\,}

\newcommand\fg{finitely generated }

\newcommand\res[2]{\text{res}^{#1}_{#2}}

\title{Associated primes in group cohomology and consequences}
\author{James A. Schafer}

\date{\today}

\begin{document}

\maketitle

\section{Introduction}

In \cite{O} Okuyama proves the following.

\begin{thm*} Let $G$ be a finite group and $k$ an algebraically closed field of characteristic $p$ dividing the order of $G$. 
\begin{enumerate}\item Let $\frak p$ be an associated prime of $H^*(G,k)$ of $\dim=s$.  Then there exists an elementary abelian $p$-subgroup $E\sub G$ of rank $s$ with $\frak p=\frak p_E$ and depth$\,H^*(C_GE,k)=s$.
\item Let $E$ be an elementary abelian $p$-subgroup of $G$ of rank $s$ and suppose depth$\,H^*(C_GE,k)=s$.  Then $\frak p_E$ is an associated prime of $H^*(G,k)$.
\end{enumerate}\end{thm*}

In \cite{S} it is indicated how, with the assistance of AI [Claude Opus 5.5 (Anthropic 2026)], this theorem can be extended to all fields of characteristic $p$.  In \cite{Da} the authors use Okuyama's theorem to give a counter example to the Conner Conjecture which states that if $G$ if a finite group and $k$ a field of characterictic $p\,\vert\,\vert\,G\,\vert$, then $\dph H^*(G,k)$ is equal to the minimum dimension of an associated prime of $H^*(G,k)$.  In \cite{DC} it is shown that if $G$ is a finite group and $C_n$ is the cyclic group of order $n$, then $G$ satisfies the Conner conjecture if and only if $G\times C_n$ does.

In this note it is shown that if $G$ and $G'$ are finite groups then $G\times G'$ satisfies the Conner Conjecture if and only if both $G$ and $G'$ do. We also show that if $k$ is field of characteristic $p$ and $P=\an_B\,\beta$ is an associated prime of $B=H^*(G,k)$, then if $\F_p$ the field of $p$-elements, $P=\an_B\,\alpha$ for some $\alpha\in H^*(G,\F_p)\sub H^*(G,k)$.
 
\section{Consequences of Okuyama's Theorem}

Let $G$, $G'$ be finite groups, $k$ a field with $\text{char}\, k=p>0$ dividing the order of $G$ and $G'$.  Denote $H^*(G,k)$ by $H(G)$ and similarly for $G'$.  

\begin{defn} For $E\sub G$ elementary abelian, let $\frak p_E=(\res GE)^{-1}\text{Rad}\,H(E,k)$.  If we need to specify the field $k$, write $\frak p_{E,k}$.\end{defn}

\begin{remark} 1) It is well-known that if $\frak p$ is an associated prime of $H(G)$ then $\frak p=\frak p_E$ for some elementary abelian subgroup $E\sub G$ and that $\frak p_E\sub\frak p_F$ if and only if $F$ is conjugate to a subgroup of $E$.
\end{remark}

Let $\kappa:H(G)\otimes H(G')\to H(G\times G')$ be the K\"unneth isomorphism.  If $E\sub G$ and $E'\sub G'$ are subgroups it is easy to see 

$$
\xymatrix{  H(G)\otimes H(G')\ar[rr]^{\res GE\otimes\res{G'}{E'}}\ar[d]^\kappa && H(E)\otimes H(E')\ar[d]^\kappa\\
H(G\times G')\ar[rr]^{\res{G\times G'}{E\times E'}}&&H(E
\times E')} 
$$

\noindent commutes.

In the following we will identify $H(G)\otimes H(G')$ with $H(G\times G')$ via $\kappa$.


\begin{prop}\label{prod} Let $E\sub G$ and $E'\sub G'$ be elementary abelian. $\frak p_E\in\text{Ass}\,H(G)$ and $\frak p_{E'}\in\text{Ass}\,H(G')$ if and only if $\frak p_{E\times E'}\in\text{Ass}\,H(G\times G')$.
\end{prop}
\begin{proof} From \cite{O}, $\frak p_E\in\text{Ass}\,H(G)$ if and only if $\dph H(C_GE)=\rk E$ and similarly for $E'$ and $E\times E'$.  Since $C_{G\times G'}(E\times E')=C_GE\times C_{G'}E'$ the K\"unneth formula gives $H(C_{G\times G'}(E\times E'))\simeq H(C_GE)\otimes H(C_{G'}E')$.  A result of Okuyama and Sasaki, \cite{OS} says that if $A$ and $B$ are non-negatively graded $k$-algebras with $A\otimes B$ N\"oetherian, then $\dph\,A\otimes B=\dph\, A+\dph\,B$, hence
$$\begin{aligned} \dph\,H(C_{G\times G'}(E&\times E'))-\rk(E\times E')\\&=(\dph\,H(C_{G}E)-\rk\,E)+(\dph\,H(C_{G'}E')-\rk\,E').\end{aligned}$$
Since all the terms are non-negative the result follows.
\end{proof}

\begin{cor} If $G$ and $G'$ are finite groups then $\omega_{G\times G'}\leq \omega_G+\omega_{G'}$.
\end{cor}
\begin{proof} If $\frak p_E$ is an associated prime of $H(G)$ of dimension $\omega_G$ and similarly for $E'\sub G'$, then $\frak p_{E\times E'}$ is an associated prime of $H(G\times G')$ of dimension $\omega_G+\omega_{G'}$ and hence $\omega_{G\times G'}\leq \omega_G+\omega_{G'}$. \end{proof}

\begin{prop}\label{10} Let $k\sub \bar k$ be fields, $G$ a finite group and $E\sub G$ elementary abelian, then $\frak p_{E,k}$ is an associated prime of $H(G,k)$ if and only if $\frak p_{E,\bar k}$ is an associated prime of $H(G,\bar k)$.
\end{prop}
\begin{proof} $\frak p_E$ is an associated prime of $H(G,k)$ if and only if $\dph\,H(C_GE,k)=\rk E$.  Since $H(U,\bar k)=H(U,k)\otimes\bar k$ for any finite group $U$ and $\dph A\otimes\bar k= \dph A$ for any non-negatively graded, \fg $k$-algebras, the result follows.
\end{proof} 

\begin{defn} 1) $\frak a(k):= \frak p_E\otimes H(G')+ H(G)\otimes\frak p_E'\sub H(G)\otimes H(G')$.
\par 2) $\frak b(k):= \frak p_{E\times E'}\sub H(G)\otimes H(G')$. \end{defn}

\begin{prop} For all fields $k$, $\frak a(k)\sub \frak b(k).$ \end{prop}
\begin{proof} Since $\frak p_E=(\res GE)^{-1}\text{Rad}\, H(E)$, we have
$$ (\res GE\otimes \res {G'}{E'})\frak a(k)\sub\text{Rad}\,H(E)\otimes H(E')+H(E)\otimes\text{Rad}\,H(E')\sub\text{Rad}(H(E)\otimes H(E')).$$ 
Therefore $\frak a(k)\sub(\res{G\times G'}{E\times E'})^{-1}\text{Rad}H(E\times E')=\frak p_{E\times E'}$.
\end{proof}

\begin{prop} Let $k$ be a perfect field and let $k\sub \bar k$ be a field extension.  Then if $\frak p_{E,k}=(\res GE)^{-1}\,\text{Rad}\,H(E,k)$, $\frak p_{E,\bar k}=\frak p_{E,k}\otimes \bar k\sub H(G,\bar k)$. \end{prop}
\begin{proof} Since $k$ is perfect the tensor product of two reduced algebras is reduced and therefore $\text{Rad}\,H(E,k)\otimes\bar k=\text{Rad}\,H(E,\bar k)$.  It follows $H(E,k)_{\text{red}}\otimes \bar k=H(E,\bar k)_{\text{red}}$.  Since 
$$  0\to \frak p_{E,k}\to H(G)\to H(E)_{\text{red}}  $$ is exact. After tensoring with $\bar k$ it remains exact and shows
$\frak p_{E,\bar k}=\frak p_{E,k}\otimes \bar k$.
\end{proof} 

\begin{cor} If $k$ is perfect, $\frak b(k)\otimes\bar k=\frak b(\bar k)$.\end{cor}
\begin{proof} $\frak b(k)=\frak p_{E\times E',k}$.\end{proof}

Let $\pi:G\times G'\to G$ and $\pi':G\times G'\to G'$ be the projections.  Then $\pi^*:H(G)\to H(G\times G')$ is given by $\pi^*(a)=a\otimes 1$ and similarly for $\pi'$.

\begin{prop} $\frak a(k)$ is the ideal generated by $\{\frak p_E\otimes 1, 1\otimes \frak p_{E'}\}\sub H(G)\otimes H(G')$.
\end{prop}
\begin{proof} This is obvious since $\alpha\otimes \beta=(\alpha\otimes 1)(1\otimes\beta)$.\end{proof}

\begin{cor} If $k$ is perfect and $k\sub \bar k$ then $\frak a(k)\otimes\bar k=\frak a(\bar k)$. \end{cor} 
\begin{proof} $\frak a(k)\otimes\bar k=\frak p_{E,k}\otimes H(G',\bar k)+H(G,\bar k)\otimes\frak p_{E',k} $ which is the ideal generated by $\frak p_{E,k}\otimes 1$ and $1\otimes\frak p_{E',k}$ in $H(G, \bar k)\otimes H(G',\bar k)$ which is the same as the ideal generated by $\frak p_{E,k}\otimes\bar k$ and $\bar k\otimes\frak p_{E',k}$ which is the ideal generated by $\frak p_{E,\bar k}$ and $\frak p_{E',\bar k}$ which in turn equals $\frak p_{E,\bar k}\otimes H(G',\bar k)+H(G,\bar k)\otimes\frak p_{E',\bar k}=\frak a(\bar k) $
\end{proof}

\begin{prop} If $\bar k$ is algebraically closed then $\frak a(\bar k)=\frak b(\bar k)$.\end{prop}
\begin{proof} Since $\bar k$ is algebraically closed the tensor product of two domains is a domain. Since $H(G)\otimes H(G')/\frak a(\bar k)\simeq H(G)/\frak p_E\otimes H(G')/\frak p_{E'}$ is a domain, $\frak a(\bar k)$ is a prime ideal of dimension $\rk E+\rk E'$. But so is $\frak p_{E\times E'}=\frak b(\bar k)$. Since $\frak a(\bar k)\sub\frak b(\bar k)$ the are equal.
\end{proof}

\begin{thm} Let $k$ be a field of characteristic $p>0$ and $E\sub G$, $E'\sub G'$ elementary abelian subroups.  Then after identifying $H(G)\otimes H(G')$ with $H(G\times G')$,
$$ \frak p_E\otimes H(G')+ H(G)\otimes\frak p_E'=\frak p_{E\times E'}.$$ \end{thm}
\begin{proof} Let $\F_p$ be the field of $p$-elements, and let 
$$0\to \frak a(\F_p)\to \frak b(\F_p)\to V\to 0 $$ be exact.  If $\bar\F_p$ is an algebraic closure of $\F_p$. Then
$$0\to \frak a(\F_p)\otimes\bar\F_p\to \frak b(\F_p)\otimes\bar\F_p\to V\otimes\bar\F_p\to 0 $$ is exact.  Since $\F_p$ is perfect this gives
$$0\to \frak a(\bar\F_p)\to \frak b(\bar\F_p)\to V\otimes\bar\F_p\to 0$$ is exact.  But $\frak a(\bar\F_p)= \frak b(\bar\F_p)$ and therefore $V\otimes\bar\F_p=0$. But this implies $V=0$ and hence $\frak a(\F_p)=\frak b(\F_p)$.

If $\F_p\sub k$, then $\frak a(\F_p)\otimes k=\frak b(\F_p)\otimes k$ and again since $\F_p$ is perfect, $\frak a(k)=\frak b(k)$.
\end{proof}

\begin{prop} Let $E\sub G$ and $E'\sub G'$ be elementary abelian. Let $\frak p_E=\an\,\alpha$ and $\frak p_{E'}=\an \beta$ be associated primes. Then $$\frak p_E\otimes H(G')+H(G)\otimes\frak p_{E'}=\an(\alpha\otimes\beta).$$

\end{prop}
\begin{proof} Since $\frak p_E=\an\,\alpha$, $\alpha:H(G)/\frak p_E\to H(G)$ is a monomorphism and similarly for $\beta$.  By exactness of the tensor product over $k$,
$$ \alpha\otimes\beta :H(G)/\frak p_E\otimes H(G')/\frak p_{E'}\to H(G)\otimes H(G')  $$
is also a monomorphism.  If $U=\frak p_E\otimes H(G')+H(G)\otimes \frak p_{E'}$, then the result follows from the commutative diagram 

\xymatrix{
0\ar[r] &U\ar[r]\ar[d]&H(G)\otimes H(G')\ar[r]\ar@{=}[d]&H(G)/{\frak p_E}\otimes H(G')/{\frak p_{E'}}\ar[r]\ar[d]^{\alpha\otimes\beta}&0\\
0\ar[r]&\an(\alpha\otimes\beta)\ar[r]&H(G)\otimes H(G')\ar[r]^{\alpha\otimes\beta}&H(G)\otimes H(G')&} 

\end{proof}

\begin{cor} If $\frak p_E=\an\alpha$ and $\frak p_{E'}=\an\beta$ are associated primes of $H(G)$ and $H(G')$ then $$\frak p_E\otimes H(G')+H(G)\otimes\frak p_{E'}=\frak p_{E\times E'}=\an(\alpha\otimes\beta)$$ is an associated prime of $H(G\times G')$.\end{cor}

\begin{thm} Let $k$ be a field of characteristic $p>0$ and $G$ a finite group with $p$ dividing the order of $G$.  If $\frak p_E$ is an associated prime of $H(G,k)$ then there exists $\alpha\in H(G,\F_p)\sub H(G,k)$ with $\frak p_E=\an_{H(G,k)}\alpha$. \end{thm}
\begin{proof} Since $\frak p_E$ is an associated prime of $H(G,k)$, $\frak p_{E,\F_p}$ is an associated prime of $H(G,\F_p)$ by \ref{10}.  Hence $\frak p_{E,\F_p}=\an\alpha$ for some $\alpha\in H(G,\F_p)$. But then $$\frak p_E=\frak p_{E,\F_p}\otimes k=(\an_{H(G,\F_p)} \alpha)\otimes k=\an_{H(G,k)}(\alpha\otimes 1).$$
If $A=H(G,k)$, $k\sub\bar k$, and $\alpha\in A$ then clearly $(\an_A\alpha)\otimes\bar k\sub\an_{A\otimes\bar k}(\alpha\otimes 1)$. Conversely if $\lambda\in A\otimes\bar k$ is homogeneous and $\lambda(\alpha\otimes 1)=0$ choose $\lambda=\sum \beta_j\otimes \gamma_j$ with $a_j\in A^n$ for some $n$, $\gamma_j\in\bar k$ and as few terms as possible.  Then $\{\gamma_j\}$ is a linearly independent set and 
$$\lambda(\alpha\otimes 1)=\sum_j \beta_j\alpha\otimes \gamma_j=0$$ and since $\{\gamma_j\}$ is linearly independent $\beta_j\alpha =0$.  I.e., $\beta_j\in\an_A\alpha$ and $\lambda\in(\an_A\alpha)\otimes\bar k$.
\end{proof}

\begin{cor} Let $k\sub \bar k$ be fields of characteristic $p>0$ and $G$ a finite group with $p$ dividing the order of $G$. Let $j:H(G,k)\to H(G,\bar k)=H(G,k)\otimes\bar k$ be the homomorphism $a\mapsto a\otimes 1$.
If $\frak p_{E,\bar k}\in\as\,H(G,\bar k)\sub\text{Spec}\,H(G,\bar k)$ then $$j_{*}(\frak p_{E,\bar k})=\frak p_{E,k}\sub\text{Spec}\, H(G,k).$$
\end{cor}
\begin{proof} Since $\frak p_{E,\bar k}\in\as\,H(G,\bar k)$, $\frak p_{E,\F_p}=\an_{H(G,\F_p)}\alpha\in\as\,H(G,\F_p)$ for some $\alpha\in H(G,\F_p)$. Then $\frak p_{E,\bar k}=\an_{H(G,\bar k)}(\alpha\otimes 1)$
and $\frak p_{E,k}=\an_{H(G,k)}(\alpha\otimes 1)$. Hence since $(\alpha\otimes 1)\otimes 1=\alpha\otimes 1$
$$ \frak p_{E,\bar k}\cap H(G,k)=\an_{H(G,\bar k)}(\alpha\otimes 1)\cap H(G,k)=\an_{H(G,k)}(\alpha\otimes 1)=\frak p_{E,k}.$$
\end{proof} 

\section{$\omega_{G\times G'}=\omega_G+\omega_{G'}$}

Let $\bar G=G\times G'$ and $\pi:G\times G'\to G$, $\pi':G\times G'\to G'$ the projections.  Let $S=\{s,s'\}\sub G\times G'$ be a subgroup.

\begin{prop} $C_{\bar G}S=C_G(\pi\,S)\times C_{G'}(\pi\,'S)$.\end{prop}
\begin{proof} Clearly $S\sub \pi\,S\times \pi'S$ and therefore $C_{\bar G}( \pi\,S\times \pi'S)\sub C_{\bar G}S$. Conversely let $(g,h)\in C_{\bar G}S$.  If $s=\pi(s,s')\in \pi\,S$, then $(gs,hs')=(g,h)(s,s')=(s,s')(g,h)=(sg,s'h)\in\bar G$ and therefore $g\in C_G(\pi\,S)$. Similarly $h\in C_{G'}(\pi'S)$ and therefore  $C_{\bar G}S\sub C_G(\pi\,S)\times C_{G'}(\pi'S)$. For any $U\sub G$ and $V\sub G'$, $C_{\bar G}(U\times V)=C_GU\times C_{G'}V$ and the result follows.
\end{proof}

\begin{thm} If $\frak p_E$ is an associated prime of $H(\bar G)$ then $E=\pi\,E\times \pi'E$ and $\frak p_{\pi\,E}\in\as H(G)$, $\frak p_{\pi'E}\in\as H(G')$.
\end{thm}
\begin{proof} Let $C=C_G(\pi\,E)$ and $C'=C_{G'}(p_HE)$. From the proposition $C_{\bar G}E=C\times C'$ and therefore $$\dph H(C_{\bar G}E)=\dph H(C\times C')=\dph H(C)\otimes H(C')=\dph H(C)+\dph H(C').$$
On the other hand since $E\sub \pi\,E\times \pi'E$, $\rk E\leq \rk \pi\,E+\rk \pi'E$,
$$\begin{aligned} \dph H(C_{\bar G}E)-\rk E&\geq \dph H(C)+\dph H(C')-\rk E\\&\geq(\dph H(C)-\rk \pi\,E)+(\dph H(C')-\rk \pi'E).\end{aligned}$$

Since $\dph H(C_UF)-\rk F\geq 0$ for any elementary abelian subgroup $F$ of a finite group $U$ and $\frak p_E$ is an associated prime of $\bar G$, i.e. $\dph H(C_{\bar G}E)-\rk E=0$. It follows $\dph H(C)-\rk \pi\,E=\dph H(C')-\rk \pi'E=0$ and therefore $\frak p_{\pi\,E}\sub H(G)$ and $\frak p_{\pi'E}\sub H(G')$ are associated primes of dimensions $\rk \pi\,E=\dph H(C)$ and $\rk \pi'E=\dph H(C')$ respectively. By \ref{prod}, $\frak p_{\pi\,E\times \pi'E}$ is an associated prime of $H(G\times G')$ of dimension 
$$ \rk \pi\,E+\rk \pi'E=\dph H(C)+\dph H(C')=\dph H(C_{\bar G}E=\rk E.$$
Since $E\sub \pi\,E\times \pi'E$, $\frak p_{\pi\,E\times \pi'E}\sub \frak p_E$ and since both are prime ideals of the same dimension they are equal and $E=\pi\,E\times \pi'E$. 
\end{proof}

\begin{thm} $\omega_{G\times G'}=\omega_G+\omega_{G'}$.\end{thm}
\begin{proof} We have shown $\omega_{G\times G'}\leq\omega_G+\omega_{G'}$. Let $\frak p_E$ be an associated prime of dimension $\omega_{G\times G'}$. The previous theorem says $E=\pi\,E\times \pi'E$ and hence $\omega_{G\times G'}=\rk \pi\,E+\rk \pi'E$. Since $\frak p_{\pi\,E}$ and $\frak p_{\pi'E}$ are associated primes of $H(G)$ and $H(G')$ respectively, $\rk \pi\,E\geq\omega_G$ and $\rk p_{\pi'E}\geq \omega_{G'}$.  Hence $\omega_{G\times G'}\geq \omega_G+\omega_{G'}$ and we have equality. \end{proof}

\begin{cor} Let $G$, $G'$ be finite groups.  $G\times G'$ satisfies the Connor conjecture if and only if $G$ and $G'$ do.\end{cor}
\begin{proof} For all finite groups $U$, $\dph H(U)\leq \omega_U$ and satisfies the Connor conjecture if and only if $\dph H(U)=\omega_U$. But $\dph H(G\times G')=\dph H(G)+\dph H(G')$ and $\omega_{G\times G'}=\omega_G+\omega_{G'}$ hence,
$$\omega_{G\times G'}-\dph H(G\times G')=(\omega_G-\dph H(G))+(\omega_{G'}-\dph H(G'))$$
and all terms are non-negative.  The result follows.\end{proof}


\begin{thebibliography}{B1}
\bibitem{B} Benson, D.J., \emph{ Dickson invariants, regularity and computation in group cohomology}, Illinois J. Math., \textbf{48}, (2004), 171-197.
\bibitem{B1} Benson, D.J., \emph{The image of the transfer map} Arch. Math. (Basel) \textbf{61}, (1993), 7-11.
\bibitem{C} Carlson, J.F., \emph{Depth and transfer in the cohomology of groups}, Math. Zeit., \textbf{218}, (1995), 461-468.
\bibitem{Da} Dai,X., Deng, W., Shi,Y.,Wu, T. Yang,Y., \emph{An exact counterexample to Carlson's conjecture on depth and associated primes}, arXiv:2607.23732, (2026).
\bibitem {DC} Dai, X. and Chao, K.F., \emph{Centralizer excess as an obstruction to Carlson's Depth Conjecture}, arXiv:2607.27672, (2026).
\bibitem{D} Duflot, J., \emph{Depth and equivariant cohomology}, Comment. Mah. Helv., \textbf{56},(1981),671-637.
\bibitem{G} Green, D.J., \emph{On Carlson's depth conjecture in group cohomology}, Math.\ Z.\ \textbf{244} (2003), 711--723.
\bibitem{OS} Okuyama, T. and Sasaki, H., \emph{Tensor products of Cohen-Macaulay rings: solution to a problem of Grothendieck}, Journal of Algebra, \textbf{252}, (2002), 65-73.
\bibitem{O} Okuyama, T. \emph{A remark on associated primes in the cohomology of a finite group}, RIMS K\^oky\^uroku, \textbf {1679}, (2010), 113-117.
\bibitem{Q} Quillen, D. \emph{The spectrum of an equivariant cohomology ring I, II}, Ann.\ of Math.\ \textbf{94} (1971), 549--572 and 573--602.
\bibitem{S} Schafer, J.A., \emph{Associated primes in group cohomology and a strange result}, arXiv:2611.03569, (2026).
\bibitem{W} Wilkerson, C.W., \emph{A primer on the Dickson invariants}, Proc. of the Northwestern Homotopy Theory Conf., Contemp. Math., \textbf{19}, AMS, (1983), 421-434. 
\end{thebibliography}
\end{document}